\pdfoutput=1
\documentclass[10pt]{amsart}

\usepackage[utf8]{inputenc}
\usepackage[T1]{fontenc}
\usepackage{url}
\usepackage[hmargin=1.3in, vmargin=1.1in]{geometry}
\usepackage{parskip}

\usepackage{amssymb}
\usepackage{amsmath}
\usepackage{amsthm}
\usepackage{mathtools}

\allowdisplaybreaks

\usepackage{enumerate}
\usepackage[shortlabels]{enumitem}

\newcommand{\Q}{\mathbb{Q}}
\newcommand{\Z}{\mathbb{Z}}
\newcommand{\del}{\partial}

\usepackage{graphicx}
\usepackage{tikz}
\usepackage[center]{caption}

\usepackage[hidelinks,bookmarksopen, bookmarksopenlevel=0]{hyperref}
\usepackage{bookmark}

\newtheorem{theor}{Theorem}
\newtheorem{thm}{Theorem}[section]
\newtheorem{prop}[thm]{Proposition}
\newtheorem{lemma}[thm]{Lemma}

\newtheorem*{thm*}{Theorem}
\newtheorem*{prop*}{Proposition}
\newtheorem*{cor*}{Corollary}

\theoremstyle{definition}

\newtheorem*{acknow}{Acknowledgements}
\newtheorem*{aiusage}{AI usage}

\theoremstyle{remark}

\begin{document}

\title{Satellite knots with Seifert fibred $0$-surgery}
\author{Patricia Sorya}
\address{University of Ottawa}
\email{psorya@uottawa.ca}
\thanks{This work was supported by the NSERC postdoctoral fellowship 598649.}

\begin{abstract}
We determine which satellite knots in $S^3$ admit a Seifert fibred $0$-surgery. We show that these are exactly the connected sums $T_{a,b} \# T_{c,d}$ of two torus knots with $ab + cd = 0$, a family that contains the generalized square knots $T_{a,b} \# T_{-a,b}$. In particular, the $0$-surgery along a prime satellite knot is never Seifert fibred.
\end{abstract}
\maketitle

\section{Introduction}\label{sec:intro}

Let $K$ be a knot in $S^3$. A fundamental problem in Dehn surgery is to understand the topology of the manifolds $S^3_K(p/q)$ obtained by $p/q$-surgery along $K$.

If $K$ is an $(a,b)$-torus knot, Moser showed that every surgery along $K$ yields a Seifert fibred manifold, except the surgery along the slope $ab$, which yields a connected sum of two lens spaces (\cite{moser}). If $K$ is hyperbolic, there are at most ten slopes yielding reducible, toroidal or Seifert fibred manifolds (\cite{lackenby_meyerhoff}; see also \cite{agol_bounds}, \cite{lackenby_word}, and \cite{gordon_survey} for a survey). By Thurston's geometrization proved by Perelman, a closed orientable $3$-manifold is hyperbolic if and only if it has none of these three properties.
These properties are not mutually exclusive. In particular, a Seifert fibred manifold may contain an incompressible torus, and a surgery yielding such a manifold is called a \textit{toroidal Seifert fibred surgery}.

Toroidal Seifert fibred surgeries appear to be rare. Among torus knots, the only example is the $0$-surgery along the trefoil, which yields a torus bundle, and Ichihara and Jong showed that this is also the only example among Montesinos knots (\cite{ichihara_jong_montesinos}; see also \cite{motegi_group_actions}). On the other hand, there exist infinitely many hyperbolic knots admitting a toroidal Seifert fibred surgery (\cite{eudave-munoz_hyperbolic}).

If $K$ is a satellite knot, its exterior contains an essential torus, which remains incompressible in all but at most three surgeries along $K$ (\cite{wu_incompressibility_1992}; see also \cite{gabai_solidtori}, \cite{gabai_1bridge}, \cite{berge_solidtori}). Hence, apart from finitely many slopes, a Seifert fibred surgery along a satellite knot is necessarily toroidal.

In this paper, we determine which satellite knots admit a Seifert fibred $0$-surgery, which turns out to be toroidal.

\begin{theor}\label{thm:classification}
Let $K$ be a satellite knot in $S^3$. Then $S^3_K(0)$ is Seifert fibred if and only if $K = T_{a,b}\# T_{c,d}$ for some non-trivial torus knots $T_{a,b}$ and $T_{c,d}$ with $ab+cd=0$.
\end{theor}

The key step in the proof of Theorem \ref{thm:classification} is to show that a satellite knot with Seifert fibred $0$-surgery is composite.

\begin{prop}\label{prop:main}
Let $K$ be a prime satellite knot in $S^3$. Then $S^3_K(0)$ is not Seifert fibred.
\end{prop}

The family from Theorem \ref{thm:classification} contains the generalized square knots $T_{a,b} \# T_{-a,b}$. It also contains connected sums of torus knots that are not mirror images of each other, such as $T_{5,6} \# T_{-3,10}$. The smallest value of $|ab|=|cd|$ for which such an example occurs is $30$, since $30 = 2 \cdot 15 = 3 \cdot 10 = 5 \cdot 6$ is the smallest integer admitting distinct factorizations into a product of two coprime integers greater than $1$.

\begin{acknow}
I thank Jennifer Hom for asking me if there is a prime satellite knot that admits a Seifert fibred $0$-surgery, which motivated this work (the answer is no!), and Mike Wong for his support.
\end{acknow}

\begin{aiusage}
This paper was prepared with the assistance of Claude Opus 5.5, a large language model developed by Anthropic, used through Claude Code. The main result and the proof ideas are mine: I provided the strategy of the proof, the statements of the main lemmas and sketches of their proofs, including the results from the literature on which they rely (Gabai, Gordon, Greene, Baker--Motegi and Ni--Zhang). The model was used to turn these sketches into written proofs, to identify gaps and propose ways to fill them, to propose proofs of routine steps (such as the homology computation of Lemma \ref{lemma:homologyVP}), to check the computations and the logical structure of the proof, to locate statements in the literature and retrieve bibliographic data from MathSciNet, and to help with the content of the introduction and the \LaTeX{} formatting. The current version was reached through a back-and-forth with the model. At each iteration, every single sentence was reviewed; in the end, most sentences were reworked by me. The full discussion with the model is available at \url{https://github.com/psorya/math}.
\end{aiusage}

\section{Notation and preliminaries}\label{sec:notation}

Let $K$ be a knot in $S^3$. We denote by $S^3_K$ the exterior of $K$ in $S^3$, i.e., the manifold obtained by removing the interior of a closed tubular neighbourhood $\nu K$ of $K$ in $S^3$. We write $P(J)$ for the satellite knot with pattern $P$ and companion knot $J$. The \textit{winding number} of $P$ is the absolute value of the algebraic intersection number between $P$ and an essential disc in $V = S^1 \times D^2$. The exterior of the satellite $P(J)$ is a gluing $V_P \cup S^3_J$, where $V_P$ denotes the exterior of $P$ seen as a knot in $V$. We call $V_P$ the \textit{pattern space} associated to $P$.

For $T$ a torus, fix a basis $\{\mu, \lambda\}$ of $H_1(T; \Z) \cong \Z \oplus \Z$. A simple closed curve on $T$ represents a class $p\mu + q\lambda$ up to sign, where $p$ and $q$ are coprime. We denote this class by $p/q \in \Q \cup \{1/0\}$ and we call it a \textit{slope}. The \textit{distance} between two slopes $p/q$ and $r/s$ is the number $|ps - qr|$.

We denote by $S^3_K(p/q)$ the $p/q$-Dehn surgery along $K$, where slopes on $\del S^3_K$ are expressed in terms of the meridian and the longitude of $K$.

Let $K = P(J)$ be a satellite knot. We denote the boundary components of the pattern space $V_P$ by $\mathcal{P} = \del \nu P$ and $\mathcal{T} = \del S^3_J$. We denote by $\mu_K$ and $\lambda_K$ the meridian and the longitude of $K$ on $\mathcal{P}$, and by $\mu_J$ and $\lambda_J$ the meridian and the longitude of $J$ on $\mathcal{T}$. Slopes on $\mathcal{P}$ and $\mathcal{T}$ are expressed in terms of these bases. For slopes $\alpha$ on $\mathcal{P}$ and $\beta$ on $\mathcal{T}$, we denote by $V_P(\alpha, \beta)$ the manifold obtained from $V_P$ by Dehn filling $\mathcal{P}$ along $\alpha$ and $\mathcal{T}$ along $\beta$, and we write $*$ in place of $\alpha$ or $\beta$ when the corresponding boundary component is left unfilled. In particular, $S^3_K(p/q) = V_P(p/q, *) \cup_{\mathcal{T}} S^3_J$ for any slope $p/q$ on $\mathcal{P}$.

\section{Seifert fibred sides}\label{sec:companiontorus}

Throughout this section, let $K = P(J)$ be a satellite knot, where $P$ has winding number $w$. Recall that $V_P(0, *)$ denotes the $0$-filling of $V_P$ along $\mathcal{P}$, and that
\[S^3_K(0) = V_P(0, *) \cup_{\mathcal{T}} S^3_J.\]
The goal of this section is to prove the following.

\begin{prop}\label{prop:SFsides}
	 Let $K = P(J)$ be a satellite knot such that $S^3_K(0)= V_P(0, *) \cup_{\mathcal{T}} S^3_J$ is Seifert fibred. Then $V_P(0, *)$ and $S^3_J$ are Seifert fibred. In particular, $J$ is a torus knot.
\end{prop}

\begin{lemma}\label{lemma:VPirreducible}
Let $K = P(J)$ be a satellite knot such that $S^3_K(0)$ is Seifert fibred. Then $V_P(0, *)$ is irreducible and $\mathcal{T}$ is incompressible in $V_P(0, *)$.
\end{lemma}
\begin{proof}
Since $P$ is not contained in a $3$-ball in $V$ and the slope $0$ on $\mathcal{P}$ is not the meridian of $P$, Gabai's theorem on surgeries along knots in solid tori (\cite[Theorem 1.1]{gabai_solidtori}) implies that one of the following holds:
\begin{enumerate}
\item $V_P(0, *)$ is a solid torus and $P$ is a $0$- or $1$-bridge braid in $V$;
\item $V_P(0, *) = W_1 \# W_2$, where $W_2$ is a closed $3$-manifold such that $H_1(W_2; \Z)$ is finite and non-trivial;
\item $V_P(0, *)$ is irreducible and $\mathcal{T}$ is incompressible in $V_P(0, *)$.
\end{enumerate}

We show that (1) and (2) cannot occur.

Suppose (1) holds. By \cite[Lemma 3.3]{gordon_satellite}, we have $H_1(V_P(0, *); \Z) \cong \Z \oplus (\Z/w\Z)$, which implies that $w = 1$. The only $0$- or $1$-bridge braid with winding number $1$ is the core of $V$, contradicting $P$ being a pattern.

Case (2) does not occur, since $V_P(0, *) = W_1 \# W_2$ implies that \[\Z \cong H_1(S^3_K(0); \Z) \cong H_1(W_1 \cup S^3_J; \Z) \oplus H_1(W_2; \Z),\] in which case $H_1(W_2; \Z)$ is either trivial or $\Z$.
\end{proof}

\begin{proof}[Proof of Proposition \ref{prop:SFsides}]
By Lemma \ref{lemma:VPirreducible}, $\mathcal{T}$ is incompressible in $S^3_K(0)$, so it is either horizontal or vertical with respect to the Seifert fibration.

The torus $\mathcal{T}$ cannot be horizontal, since otherwise $S^3_J$ would be a twisted $I$-bundle $F \tilde{\times} I$ over a compact surface $F$ (\cite[VI.34]{jaco_lectures}), so that $H_1(F; \Z) \cong H_1(S^3_J; \Z) \cong \Z$. This means that $F$ is a M\"obius band and $S^3_J = F \tilde{\times} I \cong S^1 \times D^2$, a contradiction. Hence, $\mathcal{T}$ is vertical and the rest of the statement follows.
\end{proof}
\section{Composite knots}\label{sec:composite}

In this section, we prove Theorem \ref{thm:classification} for composite knots.

Let $K = K_1 \# K_2$ be a composite knot, where $K_1$ and $K_2$ are non-trivial knots. Recall that the exterior of $K$ can be described as $S^3_K = S^3_{K_1} \cup (F \times S^1) \cup S^3_{K_2}$, where $F$ is a planar surface with three boundary components, and a regular fibre of the composing space $F \times S^1$ is a meridian of $K$, $K_1$ and $K_2$ on the corresponding boundary components. For $i = 1, 2$, we denote by $\mu_i$ and $\lambda_i$ the meridian and longitude of $K_i$. Integral surgeries along $K$ are described as follows; see \cite[Lemma 1.3]{sorya_shared} for a proof.

\begin{lemma}\label{lemma:compositegluing}
Let $K = K_1 \# K_2$ be a composite knot and let $n \in \Z$. The manifold $S^3_K(n)$ is homeomorphic to $S^3_{K_1} \cup_\phi S^3_{K_2}$, where the gluing map $\phi$ is given by
\begin{align*}
\phi : \pi_1(\del S^3_{K_1}) &\longrightarrow \pi_1(\del S^3_{K_2})\\
\mu_1 &\longmapsto \mu_2\\
\lambda_1 &\longmapsto -n\mu_2 - \lambda_2.
\end{align*}
\end{lemma}

In particular, $S^3_K(0) \cong S^3_{K_1} \cup_\phi S^3_{K_2}$ with $\phi(\mu_1) = \mu_2$ and $\phi(\lambda_1) = -\lambda_2$, so that a slope $r/s$ on $\del S^3_{K_1}$ is identified with the slope $-r/s$ on $\del S^3_{K_2}$. We denote by $\mathcal{T}$ the torus $\del S^3_{K_1} = \del S^3_{K_2}$ in $S^3_K(0)$.

We first show that the condition in Theorem \ref{thm:classification} is sufficient.

\begin{prop}\label{prop:compositeSF}
Let $K = T_{a,b} \# T_{c,d}$, where $T_{a,b}$ and $T_{c,d}$ are non-trivial torus knots such that $ab + cd = 0$. Then $S^3_K(0)$ is a toroidal Seifert fibred manifold with base orbifold $S^2(|a|, |b|, |c|,|d|)$.
\end{prop}
\begin{proof}
By Lemma \ref{lemma:compositegluing}, $S^3_K(0) \cong S^3_{T_{a,b}} \cup_\phi S^3_{T_{c,d}}$, where $\phi(\mu_1) = \mu_2$ and $\phi(\lambda_1) = -\lambda_2$.
The regular fibres of $S^3_{T_{a,b}}$ and $S^3_{T_{c,d}}$ have respective slopes $ab$ and $cd$ on $\mathcal{T}$. Since $ab = -cd$, we have
\[\phi(ab\mu_1 + \lambda_1) = ab\mu_2 - \lambda_2 = -(cd\mu_2 + \lambda_2).\]

Hence, the gluing map identifies a regular fibre of $S^3_{T_{a,b}}$ with a regular fibre of $S^3_{T_{c,d}}$ along $\mathcal{T}$ and the Seifert fibred structures of $S^3_{T_{a,b}}$ and $S^3_{T_{c,d}}$ extend to a Seifert fibred structure on $S^3_K(0)$. Its base orbifold is obtained by gluing the base orbifolds $D^2(|a|, |b|)$ and $D^2(|c|,|d|)$ of $S^3_{T_{a,b}}$ and $S^3_{T_{c,d}}$ along their boundary, which gives $S^2(|a|, |b|, |c|,|d|)$.
\end{proof}

We now show that the condition in Theorem \ref{thm:classification} is necessary for $K$ a composite knot. We can express $K$ as the satellite knot $P(K_2)$, where $P$ is the connected sum of $K_1$ and the core of $V$, so that $V_P = S^3_{K_1} \cup (F \times S^1)$, a \emph{composing pattern space}. Since the slope $0$ on $\mathcal{P}$ meets the regular fibre $\mu_K$ of $F \times S^1$ exactly once, the $0$-filling of $F \times S^1$ along $\mathcal{P}$ is homeomorphic to $T^2 \times I$. Hence, $V_P(0, *) \cong S^3_{K_1}$.

\begin{prop}\label{prop:compositeonlyif}
Let $K$ be a composite knot. If $S^3_K(0)$ is Seifert fibred, then $K = T_{a,b} \# T_{c,d}$ for some non-trivial torus knots $T_{a,b}$ and $T_{c,d}$ such that $ab + cd = 0$.
\end{prop}
\begin{proof}
Write $K = K_1 \# K_2 = P(K_2)$ as above. By Proposition \ref{prop:SFsides}, $V_P(0, *) \cong S^3_{K_1}$ and $S^3_{K_2}$ are Seifert fibred. Therefore, $K_1$ and $K_2$ are torus knots $T_{a,b}$ and $T_{c,d}$, and the regular fibres of $S^3_{K_1}$ and $S^3_{K_2}$ have respective slopes $ab$ and $cd$ on $\mathcal{T}$. The gluing map $\phi$ of Lemma \ref{lemma:compositegluing} identifies these regular fibres, that is,
\[\phi(ab\mu_1 + \lambda_1) = ab\mu_2 - \lambda_2 = \pm(cd\mu_2 + \lambda_2).\]
Hence, $ab + cd = 0$.
\end{proof}

By combining Propositions \ref{prop:compositeSF} and \ref{prop:compositeonlyif}, we have that a composite knot $K$ has Seifert fibred $0$-surgery if and only if $K = T_{a,b} \# T_{c,d}$ for some non-trivial torus knots $T_{a,b}$ and $T_{c,d}$ such that $ab + cd = 0$. This establishes Theorem \ref{thm:classification} for composite knots.

\section{Winding number one}\label{sec:windingone}

By Section \ref{sec:composite}, it remains to show that if $K$ is a satellite knot such that $S^3_K(0)$ is Seifert fibred, then $K$ is a composite knot (Proposition \ref{prop:main}).

The first step towards Proposition \ref{prop:main} is to show that $P$ has winding number one, which is the goal of this section.

\begin{prop}\label{prop:windingone}
Let $K = P(J)$ be a satellite knot such that $S^3_K(0)$ is Seifert fibred. Then $P$ has winding number $w=1$.
\end{prop}

\begin{lemma}\label{lemma:homologyVP}
Let $K = P(J)$ be a satellite knot, where $P$ has winding number $w$, and let $p/q$ and $r/s$ be slopes on $\mathcal{P}$ and $\mathcal{T}$, respectively. Let $d = \gcd(p, s, w)$ and $\Delta = ps - qrw^2$. If $d \neq 0$, then
\[H_1(V_P(p/q, r/s); \Z) \cong \Z/d\Z \oplus \Z/(\Delta/d)\Z,\]
and if $d = 0$, then $H_1(V_P(p/q, r/s); \Z) \cong \Z \oplus \Z$.
\end{lemma}
\begin{proof}\predisplaypenalty=0
The group $H_1(V_P; \Z) \cong \Z \oplus \Z$ is generated by $\mu_K$ and $\lambda_J$, and we have $\mu_J = w\mu_K$ and $\lambda_K = w\lambda_J$ in $H_1(V_P; \Z)$. The $p/q$-filling along $\mathcal{P}$ adds the relation $p\mu_K + q\lambda_K = p\mu_K + qw\lambda_J = 0$, and the $r/s$-filling along $\mathcal{T}$ adds the relation $r\mu_J + s\lambda_J = rw\mu_K + s\lambda_J = 0$. Hence,
\[H_1(V_P(p/q, r/s); \Z) \cong \frac{\Z \oplus \Z} {\left(\begin{matrix} p & rw \\ qw & s \end{matrix}\right)}.\]
The determinant of the matrix is $\Delta$. Since $\gcd(p, q) = \gcd(r, s) = 1$, we have $\gcd(p, qw) = \gcd(p, w)$ and $\gcd(rw, s) = \gcd(w, s)$, so the greatest common divisor of the entries is $\gcd(p, qw, rw, s) = d$. If $d = 0$, the matrix is zero. Otherwise, its Smith normal form is $\mathrm{diag}(d, \Delta/d)$.
\end{proof}

\begin{lemma}\label{lemma:twolensspaces}
Let $K = P(J)$ be a satellite knot such that $S^3_K(0)$ is Seifert fibred. Then $V_P(0, *)$ is Seifert fibred with base orbifold $D^2(\alpha_1, \alpha_2)$ where $\alpha_1, \alpha_2 \geq 2$.
\end{lemma}
\begin{proof}
A Seifert fibred surgery along a knot has base orbifold $S^2$ or $\mathbb{RP}^2$ (\cite[Section 1]{eudave-munoz_hyperbolic}). Since $H_1(S^3_K(0); \Z)$ is infinite, it must fibre over $S^2$. By Proposition \ref{prop:SFsides}, the projection of $\mathcal{T}=V_P(0, *) \cap S^3_J$ splits the $S^2$ base orbifold into the $D^2$ base orbifolds of $V_P(0, *)$ and $S^3_{J}$.

Let $D^2(\alpha_1, \ldots, \alpha_k)$ be the base orbifold of $V_P(0, *)$, for some $\alpha_i \geq 2, i=1,\ldots, k$. We have $k \geq 2$ because $V_P(0, *)$ is not a solid torus by Lemma \ref{lemma:VPirreducible}.

The regular fibre of $V_P(0, *)$ has slope $ab$ along $\mathcal{T}$ since it corresponds to the regular fibre of $S^3_{J}=S^3_{T_{a,b}}$ in $S^3_K(0)$. We therefore have
\[V_P(0, ab) \cong L(\alpha_1, \beta_1) \# \cdots \# L(\alpha_k, \beta_k)\]
for some integers $\beta_i$ coprime with $\alpha_i, i=1,\ldots,k$.

Since the slope $ab$ has distance $1$ with the meridian of the solid torus $V$, the filling $V_P(*, ab)$ is the exterior of a knot $P'$ in $S^3$, whose meridian is $\mu_K$. Since the slope $0$ on $\mathcal{P}$ meets $\mu_K$ exactly once, $V_P(0, ab)$ is obtained by integral Dehn surgery along $P'$. By \cite[Theorem 1.5]{greene_lspace}, $k = 2$.
\end{proof}

\begin{proof}[Proof of Proposition \ref{prop:windingone}]
By Lemmas \ref{lemma:twolensspaces} and \ref{lemma:homologyVP}, $H_1(V_P(0, ab); \Z)$ is isomorphic to both $(\Z/\alpha_1\Z) \oplus (\Z/\alpha_2\Z)$ and $\Z/(|ab|w^2)\Z$. Hence, $w \neq 0$, $\alpha_1$ and $\alpha_2$ are coprime, and $\alpha_1\alpha_2 = |ab|w^2$.

The group $H_1(S^3_K(0); \Z) \cong \Z$ is generated by $\mu_K$. A regular fibre of $V_P(0, *)$ represents $(abw)\mu_K$ in homology and is homologous to $\alpha_i$ times the exceptional fibre of order $\alpha_i$, so $\alpha_i$ divides $abw$ for both $i = 1, 2$. As $\alpha_1$ and $\alpha_2$ are coprime, it follows that $\alpha_1\alpha_2=|ab|w^2$ divides $abw$. Since $w \neq 0$, we obtain $w = 1$.
\end{proof}

\section{Proof of Theorem \ref{thm:classification}}\label{sec:proof}

In this section, we write $\infty$ for the slope $1/0$ on $\mathcal{T}$, i.e., the slope of $\mu_J$. The last step of the proof of Proposition \ref{prop:main} uses the following version of a result of Baker and Motegi.

\begin{thm}[{\cite[Theorem 2.1]{bakermotegi}}]\label{thm:bakermotegi}
Let $K = P(J)$ be a satellite knot such that $V_P(0, \infty) \cong S^3$, and let $C$ be the core of the solid torus attached to $\mathcal{T}$ in $V_P(0, \infty)$. If $\mu_J$ and $\mu_K$ do not cobound an annulus in $V_P$, then $n$ is a non-characterizing slope for $C$ for all but finitely many $n \in \Z$.
\end{thm}

Theorem \ref{thm:bakermotegi} follows from \cite[Theorem 2.1]{bakermotegi} after the following change of notation and basis. Regard $V$ as the exterior of an unknot $U$ in $S^3$, so that the link $k \cup c$ of \cite[Theorem 2.1]{bakermotegi} is $P \cup U$, and $V_P$ is its exterior, with $\mu_U = \lambda_J$ and $\lambda_U = \mu_J$. Then $V_P(0, \infty)$ is the $(0, 0)$-surgery along $P \cup U$, the knot $C$ is the dual of $U$, and $\mu_J$ and $\mu_K$ cobound an annulus in $V_P$ if and only if $U$ is a meridian of $P$.

\begin{lemma}\label{lemma:fillingS3}
Let $K = P(J)$ be a satellite knot such that $S^3_K(0)$ is Seifert fibred. Then $V_P(0, \infty) \cong S^3$.
\end{lemma}
\begin{proof}
The group $H_1(V_P; \Z)$ is generated by $\mu_K$ and $\lambda_J$. By Proposition \ref{prop:windingone}, $P$ has winding number $1$, so that $\mu_J = \mu_K$ and $\lambda_K = \lambda_J$ in $H_1(V_P; \Z)$. Hence, $H_1(V_P(0, \infty); \Z) = H_1(V_P(\lambda_K, \mu_J); \Z) = 0$.

By Lemma \ref{lemma:twolensspaces}, $V_P(0, *)$ is Seifert fibred with base orbifold $D^2(\alpha_1, \alpha_2)$. The regular fibres have distance $1$ with $\mu_J=\infty$, so $V_P(0, \infty)$ is Seifert fibred with base orbifold $S^2(\alpha_1, \alpha_2)$. Hence, $V_P(0, \infty)$ is a lens space. The only lens space with trivial first homology is $S^3$.
\end{proof}

\begin{lemma}\label{lemma:coretorusknot}
Let $K = P(J)$ be a satellite knot such that $S^3_K(0)$ is Seifert fibred, and let $C$ be the core of the solid torus attached to $\mathcal{T}$ in $V_P(0, \infty) \cong S^3$. Then $C$ is a non-trivial torus knot in $S^3$.
\end{lemma}
\begin{proof}
By Lemma \ref{lemma:fillingS3}, $V_P(0, *)$ is the exterior of the knot $C$ in $V_P(0, \infty) \cong S^3$. By Lemma \ref{lemma:twolensspaces}, $V_P(0, *)$ is Seifert fibred with base orbifold $D^2$ with two cone points, so $C$ is a non-trivial torus knot.
\end{proof}

\begin{proof}[Proof of Proposition \ref{prop:main}]
Let $K = P(J)$ be a satellite knot such that $S^3_K(0)$ is Seifert fibred. We show that $K$ is composite. By Lemmas \ref{lemma:fillingS3} and \ref{lemma:coretorusknot}, we have $V_P(0, \infty) \cong S^3$ and $C$ is a non-trivial torus knot. A torus knot has infinitely many integer characterizing slopes (\cite[Theorem 1.3]{nizhang}). Hence, by Theorem \ref{thm:bakermotegi}, $\mu_J$ and $\mu_K$ cobound an annulus in $V_P$. Therefore, $V_P$ is a composing pattern space and $K$ is a composite knot.
\end{proof}

\begin{proof}[Proof of Theorem \ref{thm:classification}]
Suppose $K$ is a satellite knot such that $S^3_K(0)$ is Seifert fibred. Then by Proposition \ref{prop:main}, $K$ is composite and by Proposition \ref{prop:compositeonlyif}, it is a connected sum of torus knots as in the statement. The converse is Proposition \ref{prop:compositeSF}.
\end{proof}

\bibliographystyle{amsalpha}
\bibliography{refs}

\providecommand{\bysame}{\leavevmode\hbox to3em{\hrulefill}\thinspace}
\providecommand{\MR}{\relax\ifhmode\unskip\space\fi MR }
\providecommand{\MRhref}[2]{%
  \href{http://www.ams.org/mathscinet-getitem?mr=#1}{#2}
}
\providecommand{\href}[2]{#2}
\begin{thebibliography}{EMn02}

\bibitem[Ago00]{agol_bounds}
Ian Agol, \emph{Bounds on exceptional {D}ehn filling}, Geom. Topol. \textbf{4}
  (2000), 431--449. \MR{1799796}

\bibitem[Ber91]{berge_solidtori}
John Berge, \emph{The knots in {$D^2\times S^1$} which have nontrivial {D}ehn
  surgeries that yield {$D^2\times S^1$}}, Topology Appl. \textbf{38} (1991),
  no.~1, 1--19. \MR{1093862}

\bibitem[BM18]{bakermotegi}
Kenneth~L. Baker and Kimihiko Motegi, \emph{Noncharacterizing slopes for
  hyperbolic knots}, Algebr. Geom. Topol. \textbf{18} (2018), no.~3,
  1461--1480. \MR{3784010}

\bibitem[EMn02]{eudave-munoz_hyperbolic}
Mario Eudave-Mu\~{n}oz, \emph{On hyperbolic knots with {S}eifert fibered {D}ehn
  surgeries}, Topology Appl. \textbf{121} (2002), no.~1-2, 119--141.
  \MR{1903687}

\bibitem[Gab89]{gabai_solidtori}
David Gabai, \emph{Surgery on knots in solid tori}, Topology \textbf{28}
  (1989), no.~1, 1--6. \MR{991095}

\bibitem[Gab90]{gabai_1bridge}
\bysame, \emph{{$1$}-bridge braids in solid tori}, Topology Appl. \textbf{37}
  (1990), no.~3, 221--235. \MR{1082933}

\bibitem[Gor83]{gordon_satellite}
C.~McA. Gordon, \emph{Dehn surgery and satellite knots}, Trans. Amer. Math.
  Soc. \textbf{275} (1983), no.~2, 687--708. \MR{682725}

\bibitem[Gor98]{gordon_survey}
\bysame, \emph{Dehn filling: a survey}, Knot theory ({W}arsaw, 1995), Banach
  Center Publ., vol.~42, Polish Acad. Sci. Inst. Math., Warsaw, 1998,
  pp.~129--144. \MR{1634453}

\bibitem[Gre15]{greene_lspace}
Joshua~Evan Greene, \emph{L-space surgeries, genus bounds, and the cabling
  conjecture}, J. Differential Geom. \textbf{100} (2015), no.~3, 491--506.
  \MR{3352796}

\bibitem[IJ10]{ichihara_jong_montesinos}
Kazuhiro Ichihara and In~Dae Jong, \emph{Toroidal {S}eifert fibered surgeries
  on {M}ontesinos knots}, Comm. Anal. Geom. \textbf{18} (2010), no.~3,
  579--600. \MR{2747439}

\bibitem[Jac80]{jaco_lectures}
William Jaco, \emph{Lectures on three-manifold topology}, CBMS Regional
  Conference Series in Mathematics, vol.~43, American Mathematical Society,
  Providence, RI, 1980. \MR{565450}

\bibitem[Lac00]{lackenby_word}
Marc Lackenby, \emph{Word hyperbolic {D}ehn surgery}, Invent. Math.
  \textbf{140} (2000), no.~2, 243--282. \MR{1756996}

\bibitem[LM13]{lackenby_meyerhoff}
Marc Lackenby and Robert Meyerhoff, \emph{The maximal number of exceptional
  {D}ehn surgeries}, Invent. Math. \textbf{191} (2013), no.~2, 341--382.
  \MR{3010379}

\bibitem[Mos71]{moser}
Louise Moser, \emph{Elementary surgery along a torus knot}, Pacific J. Math.
  \textbf{38} (1971), 737--745. \MR{383406}

\bibitem[Mot03]{motegi_group_actions}
Kimihiko Motegi, \emph{Dehn surgeries, group actions and {S}eifert fiber
  spaces}, Comm. Anal. Geom. \textbf{11} (2003), no.~2, 343--389. \MR{2014880}

\bibitem[NZ14]{nizhang}
Yi~Ni and Xingru Zhang, \emph{Characterizing slopes for torus knots}, Algebr.
  Geom. Topol. \textbf{14} (2014), no.~3, 1249--1274. \MR{3190593}

\bibitem[Sor26]{sorya_shared}
Patricia Sorya, \emph{On the number of shared {D}ehn surgeries between two
  knots}, 2026, arXiv:2607.07876.

\bibitem[Wu92]{wu_incompressibility_1992}
Ying~Qing Wu, \emph{Incompressibility of surfaces in surgered {$3$}-manifolds},
  Topology \textbf{31} (1992), no.~2, 271--279. \MR{1167169}

\end{thebibliography}

\end{document}